\documentclass[11pt,a4paper, reqno]{amsart}
\usepackage[utf8]{inputenc}
\usepackage{lmodern,amsmath,amssymb,amsthm,mathtools,microtype}
\usepackage[margin=25mm,headheight=20pt]{geometry}
\usepackage{xcolor,fancyhdr,enumitem}
\definecolor{navy}{HTML}{173750}
\definecolor{teal}{HTML}{006961}
\usepackage[colorlinks,linkcolor=navy,citecolor=teal,urlcolor=teal]{hyperref}

\newtheorem*{mainthm}{Main theorem}
\setlist{nosep,leftmargin=1.6em,itemsep=3pt}
\newtheorem{prop}{Proposition}[section]
\newtheorem{lem}[prop]{Lemma}
\newcommand{\N}{\mathbb N}
\newcommand{\ind}{\operatorname{ind}}

\newcommand{\eps}{\varepsilon}

\newcommand{\lab}[1]{\par\smallskip\noindent\textit{#1.}\enspace\ignorespaces}
\newcommand{\sect}[1]{\section{#1}}

\newcommand{\M}{\mathcal M}
\newcommand{\Ct}{\mathcal C}

\usepackage{setspace}

\hypersetup{pdftitle={A regular (LB)-space which is not complete},
 pdfauthor={Angela A. Albanese, José Bonet, Leonhard Frerick, Alfred Peris, Sven-Ake Wegner, Jochen Wengenroth}}
\begin{document}
$ $
\vspace{10pt}
\begin{center}
{\LARGE A regular (LB)-space which is not complete}

\bigskip\medskip

\normalsize Angela A. Albanese \quad Jos\'e Bonet \quad Leonhard Frerick\\[4pt]
\normalsize Alfred Peris \quad Sven-Ake Wegner \quad Jochen Wengenroth

\bigskip\medskip

\begin{minipage}{382pt}

\footnotesize

{\sc Abstract.} A longstanding problem in the theory of locally convex spaces, whose origins go back more than seventy years to Grothendieck's foundational work in functional analysis, asks whether every regular countable inductive limit of Banach spaces is complete. 
A solution to this problem in the negative is presented here with a construction of a regular (LB)-space which fails even to be sequentially complete.
The example is the space of continuous functions on the ordinal interval $[0,\omega^\omega]$ with values in a carefully designed regular (LB)-space $E$, but then furnished with its associated bornological topology.
The construction relies on continuous surjections between
countable compact spaces for which continuous liftings of the family of point masses require measures of arbitrarily large total variation.
We exploit this obstruction to separate uniform convergence from convergence in the associated bornological topology.
We give two further constructions. In one, all Banach steps are isomorphic to $\ell^1$ and the space has algebraic codimension one in its completion. The other yields a complete regular (LB)-space $G$ for which $c_0(G)$ and $C(K,G)$ fail to be bornological for every infinite compact Hausdorff space $K$.

\normalsize 

\end{minipage}
\end{center}

\bigskip

\setcounter{section}{-1}
\sect{Preamble: Origin of the constructions and AI disclosure}

On December 13, 2026, Alfred Peris began a discussion with OpenAI's ChatGPT  6.3 Astra Medium about the completeness problem for regular (LB)-spaces as explained in the abstract. He described an approach he and Pawe\l{} Doma\'nski had explored in 1994, based on the possibility of finding complemented copies of $c_0$ with arbitrarily large projection constants. He also supplied unpublished material from his doctoral thesis~\cite{PerPhD}, his article~\cite{Peris}, the papers of Susanne Dierolf and Pawe\l{} Doma\'nski~\cite{DD93,DD95} and the paper of Leonhard Frerick and Jochen Wengenroth~\cite{FW}.

\smallskip

The initial aim was to prepare research notes surveying the published and unpublished approaches to the problem and explaining the equivalences between some of them. Peris shared a first draft with the coauthors of the current note, all of whom had previously worked on the problem, to explore the possibility of constructing a counterexample.

\smallskip

Jochen Wengenroth pointed out that George Lowther had answered his MathOverflow question~\cite{L}, thereby settling the compact-disk selection problem raised in~\cite{FW}. Alfred Peris subsequently asked ChatGPT to incorporate George Lowther's construction into the notes. In the ensuing discussion on December 18, ChatGPT proposed using $K=[0,\omega^\omega]$ to construct a regular (LB)-space $E$ for which $C(K,E)$ is not bornological. It supplied the recursive surjections, the block norms and the cancellation argument, and generated the proofs in Sections~\ref{sec:liftings}--\ref{sec:incompleteness}.

\smallskip

The construction of the Hausdorff regular (LB)-space
with a nonconvergent Cauchy sequence, and the failure
of bornologicity of $C([0,\omega^\omega],E)$,
have been formalized in Lean~4 with Mathlib over both
the real and the complex field. The proofs were
checked by the Lean kernel. The complete formalization,
together with instructions for reproducing the
verification, is available at~\cite{LeanFormalization}. OpenAI's ChatGPT generated this formalization. The verification was repeated independently,
with the assistance of Claude (Anthropic). 

\smallskip

The day after the ordinal construction was obtained, Gabriel Navarro, colleague of Alfred Peris, submitted the completeness problem to ChatGPT in a separate conversation, using the papers of Dierolf and Doma\'nski~\cite{DD93,DD95}, Frerick and Wengenroth~\cite{FW} and Bierstedt and Bonet~\cite{BB} supplied by Peris, and following instructions by him. ChatGPT produced a six-page document containing two further constructions. Sections~\ref{sec:zero}--\ref{sec:completion} and Appendices~\ref{app:null}--\ref{app:consequences}, added in this version, reproduce the arguments of that document.

\smallskip

ChatGPT also generated a separate Lean~4 formalization on December, 21, of the principal results of these two constructions over the real and complex fields. The Lean kernel checked the proofs. The sources, verification log and instructions are available at~\cite{LeanFurther}. The formalization identifies the completion directly, whereas Section~\ref{sec:completion} uses an ambient space $F$. The illustration of proper inclusions, the auxiliary results about $F$ and the comparison remarks at the end of Appendix~\ref{app:compact} lie outside the scope of the formal check.

\smallskip

 The authors are preparing a more detailed account of the technical arguments and their historical context, with further references to the relevant literature. They are also investigating extensions of the construction and modifications that answer related questions.

 \smallskip

After the first version of this paper appeared on arXiv, and while preparing version two, 
we were informed by Lenny Neyt on December, 22, that he had independently
obtained a negative solution to the completeness problem
for regular (LB)-spaces. His construction, which he kindly
communicated to us, provides a regular (LB)-space which
fails to be sequentially complete, in the form of a sequence
space whose Banach steps are isometric to $\ell^1(\mathbb N)$.
His example was also obtained with the assistance of
ChatGPT, starting from an earlier construction of his own.
We thank him for sharing his work with us.

\section{Introduction}

A countable locally convex inductive limit of Banach spaces is regular if each bounded set is contained and bounded in one of the Banach steps. The origins of the completeness problem go back to
Grothendieck's foundational work in functional analysis.
In \cite[Chapitre~II, p.~137, Question~9]{Gro},
he explicitly asked:
\begin{center}\vspace{5pt}
\emph{Un espace $(\mathcal{LF})$ dont les parties
born\'ees et ferm\'ees sont compl\`etes,
est-il complet ?}\vspace{5pt}
\end{center}
In modern terminology, this amounts to asking whether
every quasi-complete (LF)-space is complete.
The stronger assertion that every regular (LF)-space
is complete has traditionally been attributed to
Grothendieck. Bierstedt \cite[Problem~1, p.~78]{Bie}
explicitly formulated this problem and singled out
the case of (LB)-spaces. We refer to
\cite[Introduction]{W} for a detailed account of
its history.

\smallskip

In this paper we disprove the stronger assertion,
even for (LB)-spaces, by constructing a regular
(LB)-space which fails to be sequentially complete.

\begin{mainthm}
Let $K=[0,\omega^\omega]$ with its order topology. There exists a Hausdorff regular (LB)-space $E$ for which $C(K,E)$ with the uniform topology is not bornological. Its bornologification $F$ is a Hausdorff regular (LB)-space which is not sequentially complete.
\end{mainthm}

In particular the sequential form of the completeness question has a negative answer. We work over either the real or the complex field. All inductive limits are taken in the locally convex sense.

\medskip
\begin{center}
{\sc 1.1. How the function space enters the problem}
\end{center}
\smallskip

Dierolf and Doma\'nski studied the relation between completeness, factorization of operators and spaces of vector-valued continuous functions in \cite{DD93,DD95}. Their method uses decompositions of a function into continuous summands with prescribed bounds in the successive Banach steps. We use this method in the form described by Frerick and Wengenroth \cite[pp.~505--506]{FW}. The general implication from sequential completeness to bornologicity appears in \cite[Theorem~8]{FW}. Here we construct the Cauchy sequence explicitly.

\smallskip

Write $B_i$ for the unit balls of the steps of $E$. The space $F$ has the same underlying vector space as $C(K,E)$, but in $F$ the disk
\[
  \mathcal W=\bigcup_{\ell\ge1}\sum_{i=1}^{\ell}2^{-i-1} C(K,B_i)
\]
is a zero neighbourhood. The maps in $C(K,B_i)$ are continuous into $E$ and take their values in $B_i$. We construct $f\in C(K,E)$ for which changing the values on finitely many of the ordinal blocks cannot bring $f$ into $\mathcal W$. Locally constant samples $s_n$ which vanish on all sufficiently late blocks converge uniformly to $f$. Since the two topologies coincide on the subspace of locally constant functions, $(s_n)$ is Cauchy in $F$. Yet $f-s_n\notin\mathcal W$ for every $n$.
\bigskip
\begin{center}
{\sc 1.2. The obstruction to a continuous decomposition}
\end{center}
\smallskip

The idea of using a sequence of projection problems with increasing constants occurs in an argument of P. Doma\'nski recorded in \cite[Lemma~2.5]{Peris} and in working notes of Doma\'nski and Peris on Grothendieck's problem treated here. Lowther's answer \cite{L} to the compact-disk selection question of \cite[Section~5]{FW} suggests how successive levels of accumulation can increase the cost of continuous selection. We construct surjections $\pi_j:S_j\to T_j$ with $T_j$ homeomorphic to $[0,\omega^j]$ for $j\ge1$. Each point mass on $T_j$ has a lift of norm one. A weak-star continuous family of lifts, however, has supremum norm at least $j+1$, and the estimate persists under a fixed error less than one.

\smallskip

The Banach steps are designed so that a decomposition with $\ell$ summands gives an approximate lifting on every sufficiently late block with a bound depending only on $\ell$. The key calculation is a cancellation by columns in Proposition~\ref{tail}. This lets the lifting estimate be used after the number of summands has been fixed.

\smallskip

Section~\ref{sec:preliminaries} gives the preliminary facts. Section~\ref{sec:liftings} establishes the lifting estimate. Sections~\ref{sec:steps} and~\ref{sec:decomposition} construct $E$ and the function $f$. Section~\ref{sec:incompleteness} proves the main theorem.

\medskip
\begin{center}
{\sc 1.3. Two further constructions}
\end{center}
\smallskip

Sections~\ref{sec:zero}--\ref{sec:completion} give a direct example with Banach steps isomorphic to $\ell^1$. The space has algebraic codimension one in its completion, which is not bornological. In Appendices~\ref{app:null}--\ref{app:consequences} a single complete regular (LB)-space $G$ yields a failure of bornologicity for $c_0(G)$ and for $C(K,G)$ for every infinite compact Hausdorff $K$. The truncations of a null sequence in $G$ give a nonconvergent Cauchy sequence for a regular (LB)-topology on $c_0(G)$.

\sect{Preliminaries}\label{sec:preliminaries}

Let $T_0$ be a singleton and let $T_{j+1}$ be the one-point compactification of a topological sum of countably many copies of $T_j$. For $j\ge1$ this gives $T_j\simeq[0,\omega^j]$. Indeed the first case is a convergent sequence, and successive clopen ordinal intervals of length $\omega^j$ give the induction. Similarly
\[
 K=\{\infty\}\ \cup\ \coprod_{j\ge1} T_j,\qquad \infty=\omega^\omega,
\]
where the $T_j$ are clopen and every neighbourhood of $\infty$ contains all but finitely many of them. Use $[0,\omega]$ and $(\omega^{j-1},\omega^j]$ for $j\ge2$.

\smallskip

For a compact space $T$ write $\M(T)=C(T)'$ with the variation norm. Continuity of a measure-valued map will always be specified. Weak-star continuity means continuity after testing against every member of $C(T)$.

\smallskip

For ordinal spaces see \cite[Chapter 2]{SK}, for derivatives see \cite[Section 4.5]{AK}. 
For locally convex spaces we follow \cite{MV,Jar81,Kot69}. For inductive limits see also \cite[Section~8.6]{BPC87} and \cite{W,FW}. 
\sect{A lifting obstruction of increasing size}\label{sec:liftings}
Start with the identity $\pi_0:S_0\to T_0$ on a singleton. Given $\pi_j$, form $S_{j+1}$ as the disjoint union of two compact spaces. The first is the one-point compactification of the even copies of $S_j$, the second that of the odd copies. Map each copy onto its corresponding copy of $T_j$ by $\pi_j$, and map both new points onto the single new point of $T_{j+1}$. This defines a continuous surjection $\pi_{j+1}$. Write
\[
 X_j=\M(T_j),\qquad Y_j=\M(S_j),\qquad
 q_j=(\pi_j)_*:Y_j\longrightarrow X_j .
\]
This contraction is the adjoint of the isometry $P_j u=u\circ\pi_j$. Every $\delta_t$ has a lift of norm one.

\begin{lem}\label{lift}
If $\mu:T_j\to Y_j$ is weak-star continuous and
$\sup_t\|q_j\mu(t)-\delta_t\|\le\eta<1$, then
\[
                    \sup_t\|\mu(t)\|\ \ge\ (1-\eta)(j+1).
\]
\end{lem}
\begin{proof}
First suppose the error is zero. At level zero the claim is immediate. At level $j+1$ write $r$ for the root of $T_{j+1}$ and $D_0,D_1$ for the two clopen halves of $S_{j+1}$. The numbers $a_b=\mu(r)(D_b)$ satisfy $a_0+a_1=1$. Choose $b$ with $|a_{1-b}|\ge1/2$.

\smallskip

Fix $\eps>0$. On a sufficiently late child $V$ of parity $b$, weak-star continuity at $r$ gives $|\mu(t)(D_{1-b})|\ge1/2-\eps$ for every $t\in V$. Let $W=\pi_{j+1}^{-1}(V)\subset D_b$. It is a clopen copy of $S_j$. For $t\in V$ the measure $\mu(t)$ has mass one on $W$ and total mass one. Hence its masses on $D_b\setminus W$ and $D_{1-b}$ are opposite. Its variation outside $W$ is at least $1-2\eps$.

\smallskip

The restricted measures $\mu(t)|_W$, $t\in V$, give a weak-star continuous exact lifting at level $j$ because functions on $W$ extend by zero. The induction hypothesis and additivity of variation on disjoint pieces give a supremum of at least $j+2-2\eps$. Let $\eps$ decrease to zero.

\smallskip

For general error, define $A:C(S_j)\to C(T_j)$ by
$(Av)(t)=\langle\mu(t),v\rangle$. It is bounded by uniform boundedness, with $\|A\|=\sup_t\|\mu(t)\|$. Then $\|AP_j-I\|\le\eta$, so $(AP_j)^{-1}A$ is a left inverse of $P_j$ of norm at most $\|A\|/(1-\eta)$. Its adjoint applied to point masses gives an exact lifting. This proves the estimate.
\end{proof}

\lab{Interpretation}
The lower bound applies to linear left inverses even though the family $t\mapsto\mu(t)$ is only required to be continuous. The linear operator acts on the scalar test functions. No linearity in the parameter is assumed.

\renewcommand{\theequation}{\arabic{section}.\arabic{equation}}
\sect{The Banach steps}\label{sec:steps}
For $j\ge1$ put $Z_j=X_j\oplus Y_j^j$ with its ordinary maximum norm and write $z=(x,y_1,\ldots,y_j)$. Use the predual $G_j=C(T_j)\oplus_1 C(S_j)^j$ with the sum norm. Choose a dense sequence $(u_{j,k})_{k\ge1}$ in its unit ball. Define
\[
 J_j:Z_j\longrightarrow H_j=\ell_2,\qquad
 J_jz=(2^{-k}\langle z,u_{j,k}\rangle)_{k\ge1}.
\]
It is a continuous injection. On each norm-bounded set it induces exactly the weak-star topology. Indeed the square-summable tail gives continuity into $H_j$, and norm approximation of each test function by scaled members of the dense sequence gives continuity of the inverse on bounded images.

\smallskip

For $1\le i\le j$ define the equivalent Banach norm
\begin{equation}\label{norm}
 N_{i,j}(z)=\max\left\{
 \left\|x+\sum_{m=1}^i q_j y_m\right\|,
 \ \max_{1\le m\le i}\frac{\|y_m\|}{j},
 \ \max_{i<m\le j}\frac{\|y_m\|}{m}\right\},
\end{equation}
where an empty maximum is zero. Equivalence follows by recovering $x$ from the first expression and the $y_m$. The unit ball is weak-star compact by Banach--Alaoglu and weak-star continuity of $q_j$.

\smallskip

In the Hausdorff product $P=\prod_{j\ge1}H_j$ take
\[
 E_i=\left(\bigoplus_{j<i} H_j\right)_\infty
 \oplus_\infty
 \left(\bigoplus_{j\ge i}(Z_j,N_{i,j})\right)_\infty .
\]
The second sum means all families of finite supremum norm, embedded componentwise by $J_j$. Thus block $j$ becomes the full Hilbert space at step $j+1$. Denote the unit ball of $E_i$ by $B_i$.

\begin{prop}
The inclusions $E_i\to E_{i+1}$ are continuous. The limit $E=\ind_i E_i$ is Hausdorff and regular, and every $B_i$ is closed in $E$.
\end{prop}
\begin{proof}
For $j>i$, the new first term in \eqref{norm} is at most $(i+2)N_{i,j}$, since $\|y_{i+1}\|\le(i+1)N_{i,j}$. The other terms do not increase. The transition at $j=i$ uses just one bounded map $J_i$. Each step embeds continuously into $P$, so the induced injection $E\to P$ is continuous. Each $B_i$ is a product of closed Hilbert balls and compact images of weak-star compact balls. It is closed in $P$.

\smallskip

Choose $c_i>0$ so $D_i=c_i B_i$ increase. If a bounded set $M\subset E$ were contained in no multiple of any $D_i$, choose $z_i\in M\setminus iD_i$. Separation in $P$ gives $\ell_i\in P'$ with $\sup_{D_i}|\ell_i|\le1$ and $|\ell_i(z_i)|>i$. On each step the family is uniformly bounded on its unit ball by nesting and continuity of the finitely many earlier forms. Hence $\sup_i|\ell_i|$ is a continuous seminorm on $E$, a contradiction.
\end{proof}

\sect{Pointwise smallness and the obstruction to decomposition}\label{sec:decomposition}
For $t\in T_j$ let $f(t)$ be supported on block $j$ with entry $J_j(\delta_t,0,\ldots,0)$, and put $f(\infty)=0$. Its range lies in $B_1$. Each restriction to $T_j$ is continuous into $E_{j+1}$ by the choice of $J_j$.

\begin{lem}\label{small}
For every $2\le m\le j$ one has
\[
                f(T_j)\subset m^{-1}B_1+j^{-1}B_m.
\]
Consequently $f$ is continuous at $\infty$.
\end{lem}
\begin{proof}
For each $t$ choose $s\in S_j$ with $\pi_j(s)=t$. Suppressing $J_j$ and retaining only $x$ and $y_m$, use
\[
       (\delta_t,0)=(0,\delta_s)+(\delta_t,-\delta_s).
\]
The first term has $N_{1,j}$-norm $1/m$ and the second has $N_{m,j}$-norm $1/j$. Given a zero neighbourhood $U$, first choose $m$ with $m^{-1}B_1\subset V$ where $V+V\subset U$. With $m$ fixed, $j^{-1}B_m\subset V$ eventually. This uses no continuous choice of $s$.
\end{proof}

Set $\alpha_i=2^{-i-1}$, so $\sum_i\alpha_i=1/2$. Let $\Ct_i$ consist of the continuous maps $K\to E$ with range in $B_i$, and set
\[
              \mathcal W=\bigcup_{p\ge1}\sum_{i=1}^p\alpha_i\Ct_i .
\]
This disk absorbs every bounded set of $C(K,E)$, since the union of its ranges is bounded in $E$ and $E$ is regular.

\begin{prop}\label{tail}
No continuous map agreeing with $f$ on all sufficiently late blocks belongs to $\mathcal W$.
\end{prop}
\begin{proof}
Suppose such a map is $\sum_{i=1}^p g_i$ with $g_i\in\alpha_i\Ct_i$. Fix a sufficiently large $j>p$. On $T_j$ write the $j$-th block of $g_i$ as $J_j(x_i,y_{i1},\ldots,y_{ij})$. These coordinates are weak-star continuous by continuity into $P$ and boundedness for fixed $i,j$. Injectivity gives
\[
         \sum_i x_i=\delta_t,\qquad \sum_i y_{im}=0\quad(1\le m\le j).
\]
Define $\mu_j(t)=\sum_{1\le i<m\le p}y_{im}(t)$. Summing first for each $m$ gives
\[
 \delta_t-q_j\mu_j(t)=\sum_{i=1}^p\left(x_i(t)+\sum_{m\le i}q_j y_{im}(t)\right).
\]
Thus $\|\delta_t-q_j\mu_j(t)\|\le1/2$ and $\|\mu_j(t)\|\le\sum_{i<m\le p}m\alpha_i\le p(p+1)/4$. Lemma~\ref{lift} forces $(j+1)/2\le p(p+1)/4$ for arbitrarily large $j$, a contradiction.
\end{proof}

\sect{Two consequences of the same obstruction}\label{sec:incompleteness}
Let $h_n$ be $f$ on $\bigcup_{j>n}T_j$ and zero elsewhere. These maps are continuous, and $h_n\to0$ uniformly by Lemma~\ref{small}. Proposition~\ref{tail} gives $h_n\notin\mathcal W$ for every $n$. Thus $\mathcal W$ is bornivorous but is not a neighbourhood. This proves the claimed failure of bornologicity.

\medskip
\begin{center}
{\sc 6.1. The second inductive limit}
\end{center}
\smallskip

Let $F_i$ be the space of $E$-continuous functions on $K$ with values in $E_i$ and finite norm $\|g\|_{F_i}=\sup_{t\in K}\|g(t)\|_{E_i}$. Its closed unit ball is $\Ct_i$. A Cauchy sequence in this norm converges uniformly in $E_i$ to a bounded map, which is continuous into $E$ by continuity of $E_i\to E$. Thus $F_i$ is Banach. The linking maps are continuous, and regularity of $E$ applied to compact ranges gives an algebraic equality
\[
             F=\ind_i F_i=C(K,E).
\]
The identity $F\to C(K,E)$ is continuous. Every bounded set in $F$ therefore has union of ranges bounded in $E$, so is bounded in some $F_i$. This proves regularity of $F$. The disk $\mathcal W$ is a neighbourhood in $F$ because it contains $\alpha_i\Ct_i$ for each $i$.
\medskip
\begin{center}
{\sc 6.2. A Cauchy sequence without a limit}
\end{center}
\smallskip
Choose a compatible metric on $K$. For each $n$ take a finite clopen partition of mesh less than $1/n$ refining the partition into $T_1,\ldots,T_n$ and the remaining tail including $\infty$. Such partitions exist by the clopen base and compactness. Sample $f$ once on each atom, using $\infty$ on the atom containing it. Set the entire tail to zero. Call the resulting locally constant map $s_n$. Uniform continuity of $f$ and Lemma~\ref{small} give $s_n\to f$ uniformly.

\smallskip

For any absolutely convex neighbourhood $V$ in $F$, choose $b_i>0$ with $b_i\Ct_i\subset 2^{-i}V$. The disk $U=\bigcup_p\sum_{i\le p}b_i B_i$ is a neighbourhood in $E$. Every locally constant map with range in $U$ belongs to $V$. Indeed its range is finite, so choose a finite decomposition for each value, pad by zeros and use the same decomposition throughout the corresponding clopen fiber. For large $n,k$ the range of $s_n-s_k$ lies in $U$. Hence $(s_n)$ is Cauchy in $F$.

\smallskip

Any limit in $F$ would equal $f$ by the continuous identity into $C(K,E)$. But $f-s_n$ agrees with $f$ on every $T_j$ with $j>n$, so $f-s_n\notin\mathcal W$ by Proposition~\ref{tail}. Thus $F$ is not sequentially complete.

\setcounter{equation}{0}
\renewcommand{\theequation}{\arabic{equation}}
\renewcommand{\theHequation}{additional.\arabic{equation}}
\section{A regular (LB)-space with a nonconvergent Cauchy sequence}\label{sec:zero}

In this section and the next three, the notation is independent of Sections~1--6.
Over either $\mathbb K=\mathbb R$ or $\mathbb C$, there is a Hausdorff regular (LB)-space $E$ that fails sequential completeness. Every Banach step is isomorphic to $\ell^1$.

Regularity means that each bounded subset of the inductive limit is contained and bounded in one step. The question in this form is discussed in \cite[p.~182]{BB} and \cite[\S1]{W}. It differs from the question about quasi-complete (LF)-spaces in Grothendieck's thesis \cite[p.~509]{FW}. Sections~\ref{sec:zero}--\ref{sec:seq} give the proof. Section~\ref{sec:completion} identifies the completion. The appendix gives a second construction motivated by \cite{DD93,DD95,FW}.

\lab{The Banach steps}
Put $\N=\{1,2,\ldots\}$. Write $e_*$ and $e_{i,j}$ for the coordinate vectors of $Q=\ell^1(\{*\}\sqcup\N^2)$. Work in the common product
\[
 V_k=\operatorname{span}\{e_*,e_{i,j}:1\le i,j\le k\},
 \qquad \mathcal P=\prod_{k\ge1}V_k.
\]
For $n\ge1$ define $D_n$ on $Q$ by
\begin{equation}\label{alt:D}
 D_ne_*=e_*,\qquad D_ne_{i,j}=
 \begin{cases}i e_*+j^{-1}e_{i,j},&i<n,\\ e_{i,j},&i\ge n.\end{cases}
\end{equation}
Its columns have $\ell^1$-norm at most $n$. Each $(i,j)$ coordinate of $D_nx$ determines the corresponding coordinate of $x$. If $D_nx=0$, this leaves only the $*$ coordinate, which must also vanish. Hence $D_n$ is bounded and injective. Its restriction to each $V_k$ is an automorphism. For $m\ge n$, let $R_{m,n}$ act by the rule $e_{i,j}\mapsto i e_*+j^{-1}e_{i,j}$ only on rows $n\le i<m$, fixing every other basis vector. Then
\begin{equation}\label{alt:R}
 D_m=R_{m,n}D_n,\qquad R_{m,n}\text{ is injective},\qquad\|R_{m,n}\|\le m.
\end{equation}
Define $s_n(x)=\sum_{k\ge1}\|D_nx_k\|_Q$, allowing $+\infty$, and put
\begin{equation}\label{alt:E}
 E_n=\Big\{x\in\mathcal P:s_n(x)<\infty,\ \sum_{k\ge1}D_nx_k=0\Big\},
 \qquad \|x\|_n=s_n(x)\quad(x\in E_n).
\end{equation}
The map $x\mapsto(D_nx_k)_k$ is an isometry onto the kernel of summation from $(\bigoplus_k V_k)_{\ell^1}$ into $Q$. Surjectivity onto the kernel uses only the inverses on individual $V_k$. The kernel is closed, so $E_n$ is Banach. In the transformed array, delete the first allowed entry for each basis vector of $Q$, at $k=1$ for $e_*$ and $k=\max(i,j)$ for $e_{i,j}$. Its value is the negative sum of the remaining entries for that vector. Deletion has norm at most one and reconstruction has norm at most two, giving the asserted isomorphism with $\ell^1$.

By \eqref{alt:R}, $E_n\subseteq E_m$ continuously for $m\ge n$. Give $E=\bigcup_n E_n$ the locally convex inductive limit topology. All coordinate maps $x\mapsto x_k$ are continuous on each step by invertibility on $V_k$. They separate points, so $E$ is Hausdorff.

The inclusions are proper. For fixed $n$, put $x_{2j}=-x_{2j+1}=j^{-1}(e_{n,j}-ne_*)$ for $j\ge n$, and set all other slots to zero. The pairs cancel in $E_{n+1}$, with total norm $2\sum_{j\ge n}j^{-2}$, whereas $s_n(x)=2(n+1)\sum_{j\ge n}j^{-1}=\infty$.

\section{Regularity}\label{sec:regalt}
For $x\in E$ one has the crucial implication
\begin{equation}\label{alt:member}
 s_n(x)<\infty\quad\Longrightarrow\quad x\in E_n.
\end{equation}
Indeed, choose $m\ge n$ with $x\in E_m$. The sum $v=\sum_k D_nx_k$ exists in $Q$ by absolute convergence. Then $R_{m,n}v=\sum_k D_mx_k=0$, so $v=0$ by injectivity. This argument requires $x\in E$. An arbitrary element of the product can have finite $s_n$ and a nonzero sum.

Write $s_{n,K}(x)=\sum_{k=1}^K\|D_nx_k\|_Q$. Suppose $B\subseteq E$ is bounded and suppose there is no step containing $B$ as a bounded set. By \eqref{alt:member}, for each $n$ we can choose $x^{(n)}\in B$ and $K_n\in\N$ with $s_{n,K_n}(x^{(n)})>n^2$. Consider
\begin{equation}\label{alt:diag}
 p(x)=\sup_{n\ge1}\frac{s_{n,K_n}(x)}{n}.
\end{equation}
On any fixed $E_m$, the terms with $n\ge m$ are at most $\|x\|_m$ by \eqref{alt:R}. The remaining finitely many terms are continuous because they involve only finitely many coordinates. Thus $p$ is finite and continuous on every step. The inductive limit topology makes it a continuous seminorm on $E$. Yet $p(x^{(n)})>n$, a contradiction. This proves regularity. In fact \eqref{alt:member} also shows that the unit ball of $E_n$ is closed in $E$, since it equals $\bigcap_K\{x\in E:s_{n,K}(x)\le1\}$.

\section{A Cauchy sequence with no limit}\label{sec:seq}
For $r<s$ and $v\in V_r$, write $d_{r,s}(v)$ for the array with $v$ in slot $r$, $-v$ in slot $s$, and zeros elsewhere. It belongs to every step. Set
\[
 x^{[r]}=d_{1,r}(e_*)\qquad(r\ge2).
\]
Then $x^{[s]}-x^{[r]}=d_{r,s}(e_*)$ has norm $2$ in every step. To test the inductive limit topology, fix any continuous seminorm $p$ on $E$ and choose $C_m<\infty$ with $p|_{E_m}\le C_m\|\cdot\|_m$.

The key is that each difference is the sum of two vectors that can be estimated in different steps. For $s>r\ge n$ we may use the vector $e_{n,r}\in V_r$. In $E$ we have
\[
 n\,d_{r,s}(e_*)=d_{r,s}(e_{n,r})-d_{r,s}(e_{n,r}-ne_*).
\]
The first term on the right has norm $2$ in $E_1$. The second has norm $2/r$ in $E_{n+1}$ because $D_{n+1}(e_{n,r}-ne_*)=r^{-1}e_{n,r}$. Consequently
\begin{equation}\label{alt:split}
 p(x^{[s]}-x^{[r]})\le\frac{2C_1}{n}+\frac{2C_{n+1}}{nr}.
\end{equation}
Given $\eps>0$, first choose $n$ so the first term is below $\eps/2$. With this $n$ fixed, take $r$ sufficiently large. The bound holds uniformly in $s>r$, proving the Cauchy property.

Coordinate continuity forces any limit to equal $w=(e_*,0,0,\ldots)$. But $\sum_k D_nw_k=e_*\ne0$ for every $n$. Thus $w\notin E$, which proves the claimed failure of sequential completeness.\hfill$\square$

\lab{Why the two properties coexist}
The whole sequence is bounded in $E_1$. Regularity provides exactly this kind of control. It does not imply that an $E$-Cauchy sequence is Cauchy for the norm of any step. Here the pairwise distances remain equal to two.

\clearpage\section{The completion adds one dimension}\label{sec:completion}
The following consequence concerns the completion question in \cite[p.~182]{BB} and \cite[\S3]{FW}. We show that $\widehat E/E$ has algebraic dimension one and that $\widehat E$ is not bornological. In particular it cannot be an (LB)-space.

\lab{An ambient space}
Remove the summation constraint from \eqref{alt:E}. Set $F_n=\{x\in\mathcal P:s_n(x)<\infty\}$ with norm $s_n$, and let $F=\ind_n F_n$. Each $F_n$ is a Banach space by the same coordinate isometry. The diagonal argument \eqref{alt:diag} applies verbatim to $F$, since membership in $F_n$ now just means finite $s_n$. Thus $F$ is regular.

To check completeness, let $(y_\alpha)$ be any Cauchy net in $F$. The coordinates converge to an array $y\in\mathcal P$. If $s_n(y)=\infty$ for every $n$, choose $K_n$ with $s_{n,K_n}(y)>n^2$. The seminorm \eqref{alt:diag} is continuous on $F$, so $p(y_\alpha)$ is bounded by a constant $M$ on a tail. Passing to each finite prefix gives $s_{n,K_n}(y)\le nM$ for all $n$, a contradiction. Hence $y\in F$.

Let $P_N$ denote truncation after $N$ slots. For any continuous seminorm $p$ on $F$, $q(z)=\sup_N p(P_Nz)$ is continuous because the $P_N$ are contractions on every step. Choose a tail with $q(y_\alpha-y_\beta)\le\eps$ for both indices in that tail. For fixed $N$, pass to the limit in $\beta$ in the finite-dimensional range of $P_N$ to get $p(P_N(y_\alpha-y))\le\eps$. Then let $N\to\infty$, using norm convergence of truncations in a step containing $y_\alpha-y$. Thus $y_\alpha\to y$ in $F$.

\lab{The subspace topology}
Inclusion $E\to F$ is continuous. For $z\in F$ set
\[
 L_Nz=\Big(z_1,\ldots,z_N,-\sum_{k=1}^N z_k,0,0,\ldots\Big).
\]
The correction lies in $V_{N+1}$. On $F_n$, $L_N$ takes values in $E_n$ with norm at most two. If $x\in E_n$, its zero sum gives
\[
 \|L_Nx-x\|_n\le2\sum_{k>N}\|D_nx_k\|_Q\longrightarrow0.
\]
For any continuous seminorm $p$ on $E$, the continuous seminorm $\sup_N p(L_N\,\cdot\,)$ on $F$ therefore dominates $p$ on $E$. This proves the embedding.

\lab{Identifying the closure}
For each $(i,j)$, the series $\lambda_{i,j}(z)=\sum_k(z_k)_{i,j}$ converges absolutely for $z\in F$, with $|\lambda_{i,j}(z)|\le j\,s_n(z)$ on $F_n$. Thus the subspace
\[
 H=\bigcap_{i,j\ge1}\ker\lambda_{i,j}
\]
is closed. Each $\lambda_{i,j}$ vanishes on $E$ by \eqref{alt:D} and \eqref{alt:E}. If $z\in H\cap F_n$, the sum $\sum_kD_nz_k$ has only a $*$ coordinate, so equals $t(z)e_*$. Formula \eqref{alt:R} fixes $e_*$ and hence the scalar is independent of the step. Using a common step proves linearity of $t$. Now $z-t(z)w\in E_n$, so $H=E\oplus\mathbb K w$ algebraically.

The Cauchy sequence from Section~\ref{sec:seq} converges in $F$ by completeness, and its coordinate limit is $w$. Consequently $\widehat E=\overline E^{\,F}=H$.

The functional $t$ is bounded on bounded subsets of $H$ by regularity of $F$ and $|t(z)|\le s_n(z)$ on $H\cap F_n$. It vanishes on the dense subspace $E$ but $t(w)=1$. This proves nonbornologicity, since on a bornological space every bounded linear functional is continuous. On an (LB)-space this last property also follows directly by testing on the unit ball of each step.\hfill$\square$

\clearpage\appendix
\section{A second construction using null sequences}\label{app:null}
The proof in Sections~\ref{sec:zero}--\ref{sec:seq} is independent of this appendix. We use the function spaces in \cite{DD93,DD95,FW} to construct a different regular, sequentially incomplete inductive limit in Appendix~\ref{app:consequences}.

\lab{Result}
There is a complete (LB)-space $G$ for which $c_0(G)$ and $C(K,G)$, for every infinite compact Hausdorff $K$, fail to be bornological. Both function spaces carry the topology of uniform convergence. The idea is to construct a null sequence $u$ and a seminorm $P$ bounded on bounded sets. We will have $P(u)=1$ even though $P$ vanishes on every truncation of $u$.

The $a$ and $b$ coordinates below play the roles of $e_*$ and $e_{i,j}$ from \eqref{alt:D}. When a $b$ coefficient contributes to $a$, it now also contributes to a new coordinate $d$. Delaying the rescaling of $d$ until a later step will let us control the change in $a$ uniformly on compact sets.

\lab{A complete space of finite-dimensional blocks}
For each $r\ge1$, let $W_r$ be the finite-dimensional $\ell^1$ space with basis $a,b_{i,j},d_{i,j}$ for $1\le i,j\le r$. Each $G_n$ is a copy of $(\bigoplus_r W_r)_{\ell^1}$. The link $G_n\to G_{n+1}$ acts on block $r$ by $T_{n,r}$, which fixes $a$ and $b_{i,j}$ for $i\ne n$, and satisfies
\begin{equation}\label{alt:T}
\begin{aligned}
 T_{n,r}b_{n,j}&=na+j^{-1}b_{n,j}+d_{n,j},\\
 T_{n,r}d_{i,j}&=\begin{cases}
 j^{-1}d_{i,j},&n=i,\\
 r^{-1}d_{i,j},&n=i+j,\\
 d_{i,j},&\text{otherwise}.
 \end{cases}
\end{aligned}
\end{equation}
Only existing coordinates are used. These triangular maps are invertible on each block and $\|T_{n,r}\|\le n+2$. Identify $G=\ind_n G_n$ with a subspace of $\prod_r W_r$ by transporting each block back to step one. For $y\in G$, let $y_r^{(m)}$ denote block $r$ in step-$m$ coordinates. These coordinates are continuous even for $y\notin G_m$, since transport through any fixed block is finite dimensional.

An array belongs to $G_m$ exactly when $g_m(y)=\sum_r\|y_r^{(m)}\|_1$ is finite. The proof for $F$ in Section~\ref{sec:completion} gives regularity and completeness with one change. In \eqref{alt:diag} take the supremum of $A_n^{-1}\sum_{r\le K_n}\|y_r^{(n)}\|_1$, where $A_n=\prod_{k<n}(k+2)$. This controls all links into step $n$ from earlier steps. For a bounded set that fails regularity, choose violating finite sums larger than $nA_n$ as in Section~\ref{sec:regalt}. For a Cauchy net whose coordinate limit lies outside every step, choose the same violating finite sums at that limit. The resulting seminorm is respectively unbounded on the given set or on every tail of the net. Both are impossible. Block truncations are contractions on every step, so the final convergence argument in Section~\ref{sec:completion} applies as well.

\lab{A particular null sequence}
Write $[v]_{m,r}$ for $v$ supported on block $r$ at step $m$. Put $u_r=[a]_{1,r}$. For $r\ge\max(n,j)$, \eqref{alt:T} gives
\begin{equation}\label{alt:u}
 nu_r=[b_{n,j}]_{1,r}-j^{-1}[b_{n,j}]_{n+1,r}-r^{-1}[d_{n,j}]_{n+j+1,r}.
\end{equation}
Indeed $b_{n,j}$ stays unchanged until link $n$, and $d_{n,j}$ at step $n+1$ is divided by $r$ at link $n+j$. For a continuous seminorm $p$ with $p|_{G_m}\le C_m g_m$, we obtain
\[
 p(u_r)\le C_1/n+C_{n+1}/(nj)+C_{n+j+1}/(nr).
\]
Choosing first $n$, then $j$, then $r$ proves $u_r\to0$ in $G$.

\clearpage\section{An estimate on compact sets}\label{app:compact}
Write $a_r^{(m)}(y)$, $b_{r,i,j}^{(m)}(y)$ and $d_{r,i,j}^{(m)}(y)$ for the coefficients of $y_r^{(m)}$, using zero for absent coordinates. For each compact $L\subseteq G$ and each $n$ with $M=\sup_{y\in L}g_n(y)<\infty$, we claim that
\begin{equation}\label{alt:compact}
 \lim_{r\to\infty}\sup_{y\in L}\sum_{j=1}^r |b_{r,n,j}^{(n)}(y)|=0.
\end{equation}
For fixed $j$, the map $y\mapsto(b_{r,n,j}^{(n)}(y))_r$ is continuous $G\to\ell^1$. Indeed the corresponding coefficient is divided by $j$ at link $n$ and otherwise unchanged. The map has norm at most $j$ on every step. By compactness, the individual coefficients tend to zero uniformly on $L$ as $r\to\infty$.

If \eqref{alt:compact} fails, this uniform convergence for each finite set of $j$'s gives $\eta>0$, increasing $r_\ell$ and $y_\ell\in L$ such that
\[
 \sum_{j\ge\ell}|b_{r_\ell,n,j}^{(n)}(y_\ell)|>\eta.
\]
Consider the linear map $U:G\to c_0(\ell^1)$ given by
\[
 (Uy)_\ell=\big(\mathbf 1_{j\ge\ell}\,d_{r_\ell,n,j}^{(n+1)}(y)\big)_{j\ge1}.
\]
On steps through $n+1$, continuity follows by mapping forward to $G_{n+1}$ and selecting disjoint blocks. On a later step $G_t$, for $\ell>t$ and $j\ge\ell$ the coefficient is unchanged between steps $n+1$ and $t$, since $n+j>t$. Hence $\|(Uy)_\ell\|_1\le\|y_{r_\ell}^{(t)}\|_1$ for $\ell>t$, a bound tending to zero. The remaining finitely many blocks are continuous by finite-dimensional transport. This proves that $U$ is well defined and continuous.

Compact subsets of $c_0(\ell^1)$ have uniformly small tails, as follows by taking finite $\eps$-nets. This applies to $U(L)$, whereas \eqref{alt:T} gives
\[
 \|(Uy_\ell)_\ell\|_1\ge\sum_{j\ge\ell}|b_{r_\ell,n,j}^{(n)}(y_\ell)|
 -\sum_{j\ge\ell}j^{-1}|d_{r_\ell,n,j}^{(n)}(y_\ell)|>\eta-M/\ell.
\]
The contradiction proves \eqref{alt:compact}.

\lab{A seminorm on sequences with relatively compact range}
For such a sequence $z=(z_r)$ in $G$, choose by regularity a step $m$ in which its compact range closure is bounded. Define
\begin{equation}\label{alt:P}
 P(z)=\limsup_{r\to\infty}|a_r^{(m)}(z_r)|.
\end{equation}
Going from step $n$ to $n+1$ changes the coefficient by $n\sum_j b_{r,n,j}^{(n)}(z_r)$, which tends to zero by \eqref{alt:compact} whenever the range closure is bounded in step $n$. Thus \eqref{alt:P} is independent of the choice, and using a common step proves the seminorm inequality. In particular, if $g_m(z_r)\le M$ for all $r$, then $P(z)\le M$. Indeed, $\{y:g_m(y)\le M\}$ is closed in $G$ by the finite partial sum inequalities, so the bound holds on the range closure as well.

\lab{Comparison with the positive results}
The sequence $([b_{1,1}]_{1,r})_r$ is bounded, but the fixed-$j$ map above for $n=j=1$ sends it to the unit vectors of $\ell^1$. Thus $G$ is not Montel, a hypothesis in \cite[Theorem~1]{DD95}. The scalar coordinates in step one also fail the solidity used in \cite[Theorem~1]{FW}. For example, the array with blocks
\[
 y_r^{(1)}=r^{-1}b_{1,r}-r^{-1}a-d_{1,r}
\]
has step-two blocks $r^{-2}b_{1,r}$, so belongs to $G$. Keeping only the $a$ coefficients leaves the array $(-r^{-1}a)_r$, which belongs to no step.

\clearpage\section{Consequences for the function spaces}\label{app:consequences}
\lab{Null sequences}
A bounded subset of $c_0(G)$ has a bounded union of values in $G$. Its closure is bounded, hence bounded in one $G_m$. Formula \eqref{alt:P} is therefore bounded on that subset. But $P(u)=1$ since $a$ is fixed, and $P$ vanishes on every finitely supported sequence. By $u_r\to0$, the truncations of $u$ converge uniformly to $u$. This proves that $P$ is discontinuous and $c_0(G)$ is not bornological.

\lab{Continuous functions}
Let $K$ be infinite compact Hausdorff. Choose disjoint nonempty open sets $O_r$, points $t_r\in O_r$, and continuous functions $0\le\varphi_r\le1$ supported in $O_r$ with $\varphi_r(t_r)=1$. For the open sets, start at a nonisolated point and recursively retain an open neighbourhood of that point disjoint from the next $O_r$. Normality gives the functions. The seminorm $f\mapsto P((f(t_r))_r)$ on $C(K,G)$ is bounded on bounded sets by the same argument. The sum $f(t)=\sum_r\varphi_r(t)u_r$ converges uniformly by disjointness and $u_r\to0$, and defines a continuous function. Since $f(t_r)=u_r$, the seminorm equals one on $f$ and zero on its partial sums. This includes $K=\beta\N$, the case considered in \cite{DD93}.

\lab{A second regular incomplete inductive limit}
Let $X_m$ consist of all $z\in c_0(G)$ with entries in $G_m$ and $\|z\|_{X_m}=\sup_r g_m(z_r)<\infty$. This is a closed subspace of $\ell^\infty(G_m)$, since uniform convergence in $G_m$ implies uniform convergence in $G$. Then $X=\ind_m X_m$ maps continuously and bijectively onto $c_0(G)$ by regularity of $G$. Bounded sets in $X$ have their union of values bounded in one $G_m$, so $X$ is regular.

The distinction between the two topologies is visible on the truncations of $u$. They are Cauchy in $X$. For a continuous seminorm $q$ with $q|_{X_m}\le B_m\|\cdot\|_{X_m}$, apply \eqref{alt:u} on the finite interval $R\le r\le S$ and take zero elsewhere. The three arrays on the right of \eqref{alt:u} have finite support in $r$, so each belongs to its indicated $X_m$. Thus whenever $S\ge R\ge\max(n,j)$,
\[
 q\big((\mathbf 1_{R\le r\le S}u_r)_r\big)
 \le B_1/n+B_{n+1}/(nj)+B_{n+j+1}/(nR).
\]
Choose $n,j,R$ in that order. Any limit in $X$ must be $u$, yet $P$ is continuous on $X$ because $P(z)\le\|z\|_{X_m}$ on $X_m$. By \eqref{alt:P}, $P$ vanishes on every truncation and $P(u)=1$. This excludes convergence.\hfill$\square$

\begingroup
\section*{Authors' addresses}
\raggedright
\newcommand{\authoraddress}[3]{%
  \par\noindent\begin{minipage}{\linewidth}
    \raggedright\textbf{#1}\par
    #2\par
    \href{mailto:#3}{\nolinkurl{#3}}
  \end{minipage}\par\bigskip}
\newcommand{\valenciaaddress}{%
  Institut Universitari de Matemàtica Pura i Aplicada (IUMPA)\\
  Universitat Politècnica de València\\
  Camí de Vera, s/n, 46022 València, Spain}
\newcommand{\trieraddress}{%
  Fachbereich IV -- Mathematik\\
  Universität Trier\\
  54286 Trier, Germany}

\authoraddress{Angela A. Albanese}
  {Dipartimento di Matematica e Fisica “E. De Giorgi”\\
   Università del Salento\\
   C.P. 193, 73100 Lecce, Italy}
  {angela.albanese@unisalento.it}

\authoraddress{José Bonet}
  {\valenciaaddress}
  {jbonet@mat.upv.es}

\authoraddress{Leonhard Frerick}
  {\trieraddress}
  {frerick@uni-trier.de}

\authoraddress{Alfred Peris {(corresponding author)}} 
  {\valenciaaddress}
  {aperis@mat.upv.es}

\authoraddress{Sven-Ake Wegner}
  {Department of Mathematics\\
   Universität Hamburg\\
   Bundesstraße 55, 20146 Hamburg, Germany}
  {sven.wegner@uni-hamburg.de}

\authoraddress{Jochen Wengenroth}
  {\trieraddress}
  {wengenroth@uni-trier.de}
\endgroup


{\small\begin{thebibliography}{Lean26a}\setlength{\itemsep}{5pt}

\bibitem[Lean26a]{LeanFormalization}
A.~A. Albanese, J.~Bonet, L.~Frerick, A.~Peris,
S.-A.~Wegner and J.~Wengenroth,
\emph{Lean formalization of a regular (LB)-space
which is not complete},
Version 1.0.0, Zenodo, 2026.
\url{https://doi.org/10.5281/zenodo.25498478}.

\bibitem[Lean26b]{LeanFurther}
A.~A. Albanese, J.~Bonet, L.~Frerick, A.~Peris,
S.-A.~Wegner and J.~Wengenroth, 
\emph{Lean formalization of two further constructions of regular (LB)-spaces which are not sequentially complete},
Version 1.0.0, Zenodo, 2026.
\url{https://doi.org/10.5281/zenodo.25533521}.

\bibitem[AK06]{AK} F. Albiac and N. J. Kalton, \emph{Topics in Banach Space Theory}, Graduate Texts in Mathematics 233, Springer, 2006, Section 4.5, pp. 95--96.



\bibitem[Bie88]{Bie}
K. D. Bierstedt,
An introduction to locally convex inductive limits,
in: \emph{Geometrical Methods of the Theory of Fr\'echet
Spaces} (Nice, 1986),
World Scientific, Singapore, 1988, pp.~35--133.

\bibitem[BB03]{BB} K. D. Bierstedt and J. Bonet, Some aspects of the modern theory of Fr\'echet spaces, \emph{RACSAM} \textbf{97} (2003), 159--188.

\bibitem[BPC87]{BPC87} J. Bonet and P. P\'erez Carreras, \emph{Barrelled Locally Convex Spaces}, North-Holland Mathematics Studies, vol.~131, North-Holland, Amsterdam, 1987.


\bibitem[DD93]{DD93} S. Dierolf and P. Domański, Factorization of Montel operators, \emph{Studia Math.} \textbf{107} (1993), 15--32. \href{https://doi.org/10.4064/sm-107-1-15-32}{doi:10.4064/sm-107-1-15-32}.

\bibitem[DD95]{DD95} S. Dierolf and P. Domański, Bornological spaces of null sequences, \emph{Arch. Math. (Basel)} \textbf{65} (1995), 46--52. \href{https://doi.org/10.1007/BF01196579}{doi:10.1007/BF01196579}.

\bibitem[FW08]{FW} L. Frerick and J. Wengenroth, (LB)-spaces of vector-valued continuous functions, \emph{Bull. Lond. Math. Soc.} \textbf{40} (2008), 505--515. \href{https://doi.org/10.1112/blms/bdn033}{doi:10.1112/blms/bdn033}.

\bibitem[Gro55]{Gro}
A. Grothendieck,
\emph{Produits tensoriels topologiques et espaces
nucl\'eaires},
Mem. Amer. Math. Soc. \textbf{16} (1955).


\bibitem[Jar81]{Jar81} H. Jarchow, \emph{Locally Convex Spaces}, Mathematische Leitf\"aden, B.~G. Teubner, Stuttgart, 1981.

\bibitem[K\"ot69]{Kot69} G. K\"othe, \emph{Topological Vector Spaces I}, translated by D.~J.~H. Garling, Springer-Verlag, New York, 1969.

\bibitem[Low12]{L} G. Lowther, Answer to J. Wengenroth, Continuous selections from sums of compact sets, \href{https://mathoverflow.net/questions/89650}{MathOverflow 89650}, 3 March 2012.

\bibitem[MV97]{MV} R. Meise and D. Vogt, \emph{Introduction to Functional Analysis}, Oxford Graduate Texts in Mathematics 2, Clarendon Press, Oxford, 1997.

\bibitem[PerPhD]{PerPhD} A. Peris, \emph{Productos tensoriales de espacios localmente convexos casinormables y otras clases relacionadas}, Ph.D. thesis, Universitat de Val\`encia,  March 1992.

\bibitem[Per94]{Peris} A. Peris, Quasinormable spaces and the problem of topologies of Grothendieck, \emph{Ann. Acad. Sci. Fenn. Ser. A I Math.} \textbf{19} (1994), 167--203.

\bibitem[SK21]{SK} R. L. Schilling and F. K\"uhn, \emph{Counterexamples in Measure and Integration}, Cambridge University Press, 2021, \href{https://doi.org/10.1017/9781009003797.003}{Chapter 2}, pp. 36--54.


\bibitem[Weg26]{W} S.-A. Wegner, A homological approach to (Grothendieck's) completeness problem for regular LB-spaces, \href{https://arxiv.org/abs/2512.13161}{arXiv:2512.13161v2} (2026).
\end{thebibliography}
}
\end{document}